\documentclass[12pt]{article}
\usepackage{amsmath, amssymb, amscd, amsthm, amsfonts, xfrac, mathrsfs,diagbox,float}
\numberwithin{equation}{section}
\usepackage{graphicx}
\usepackage{hyperref}
\usepackage{authblk}
\usepackage{url}
\hypersetup{backref, colorlinks=true}
\newtheorem{theorem}{Theorem}[section]
\newtheorem{remark}[theorem]{Remark}
\newtheorem{corollary}[theorem]{Corollary}

\newtheorem{lemma}[theorem]{Lemma}

\newcommand{\gbinom}[2]{%
  \genfrac{[}{]}{0pt}{}{#1}{#2}_q}

\newcommand{\Zpos}{\mathbb{Z}_{\ge 0}}

\title{\textbf{Coefficientwise unimodality of partition polynomials via Gaussian binomial expansions}}
\author{Zhongjie Li}
\affil{School of Mathematics and KL-AAGDM \break Tianjin University \break Tianjin 300350, China \break\texttt{lizhongjie@tju.edu.cn}}
\date{}
\usepackage{etoolbox}

\makeatletter
\patchcmd{\@maketitle}
  {\vskip 2em}
  {\vskip\dimexpr 2em-3cm\relax}
  {}
  {\PackageWarning{title-spacing}{Title spacing patch failed}}
\makeatother
\begin{document}
\maketitle
\vspace{-2.5em}
\begingroup
\renewcommand{\thefootnote}{}
\endgroup
\vspace{0.5em}
\begin{abstract}
Guo and Zhu proved that the partition polynomial 
\begin{align*}
\prod_{k=1}^{n}(1+(2+\beta)q^k+q^{2k})
\end{align*}
is symmetric and unimodal for  every integer $n \ge 1$ and every integer $\beta$ with $0\leq\beta\leq5$. We extend their result to all real $\beta\geq0$. More strongly, when $\beta$ is an indeterminate, we prove that the differences between consecutive \(q\)-coefficients up to the midpoint are polynomials in \(\beta\) with nonnegative integer coefficients. Using the same method, we also establish coefficientwise unimodality for a staircase-marked refinement of the size generating function for partitions in a rectangle.
\end{abstract}
\vspace{0em}
\noindent\textbf{Keywords:} Partition polynomials, symmetry, coefficientwise unimodality, Gaussian
binomial coefficients.

\section{Introduction}

A polynomial $P(q) = \sum_{m=0}^{D} c_m q^m$ with nonnegative real coefficients is called
\emph{unimodal} if there exists an integer $j$, $0\le j\le D$, such that
\[
 c_0\le c_1\le\cdots\le c_j\ge c_{j+1}\ge\cdots\ge c_D.
\]
It is called \emph{symmetric} (about $D/2$) if $c_m=c_{D-m}$ for $0\le m\le D$; see Stanley~\cite{Stanley}. We allow
zero coefficients at either end of the sequence, so that $D$ need not be the degree of $P(q)$. For a symmetric polynomial, unimodality is
equivalent to $c_m\ge c_{m-1}$ for $1\le m\le\lfloor D/2\rfloor$.

Let $\Zpos[\beta]$ denote the set of polynomials in $\beta$ with nonnegative
integer coefficients. For a polynomial
$P(q;\beta)=\sum_{m=0}^{D}c_m(\beta)q^m$ with $c_m(\beta)\in\Zpos[\beta]$ satisfying $c_m(\beta) = c_{D-m}(\beta)$ for $0\le m\le D$,
we say that $P(q;\beta)$ is \emph{coefficientwise unimodal in $q$} if
\[
 c_m(\beta)-c_{m-1}(\beta)\in\Zpos[\beta]
 \qquad (1\le m\le\lfloor D/2\rfloor).
\]
In particular, $P(q;b)$ is unimodal in $q$ for each fixed real $b\ge0$.

Building on the asymptotic work of van Lint~\cite{vanLint}, Entringer~\cite{Entringer} established
the unimodality of the partition polynomials
\[
 \prod_{k=1}^{n}(1+q^k)^2
 \qquad (n\ge1).
\]
Odlyzko and Richmond~\cite{OdlyzkoRichmond} developed the analytic
approach further. They showed that, for a broad class of
sequences $\{a_i\}$ of positive integers and all sufficiently
large $n$, the coefficient sequence of
\[
  \prod_{i=1}^{n}(1+q^{a_i})
\]
is unimodal after deleting a fixed number of coefficients
from each end, where this number is independent of $n$.

Guo and Zhu~\cite{GuoZhu} studied the  partition polynomials
\begin{equation}\label{eq:B}
 B_n(q;\beta)
 =\prod_{k=1}^{n}\bigl(1+(2+\beta)q^k+q^{2k}\bigr)
 =\sum_{m=0}^{2N}b_{n,m}(\beta)q^m,
\end{equation}
where $N=\binom{n+1}{2}$. At $\beta=0$, $B_n(q; 0)$ is the polynomial studied by Entringer.
Guo and Zhu proved that $B_n(q;\beta)$ is symmetric and unimodal for
every $n\ge1$ and every integer $\beta$ with $0\le\beta\le5$. Their
proof combines a recurrence for the coefficients with analytic estimates for a trigonometric integral and computer verification for small values of $n$.

Our first result strengthens this conclusion by showing that $B_n(q;\beta)$
is coefficientwise unimodal in $q$ for every integer $n\ge1$.
In particular, $B_n(q;b)$ is unimodal in $q$ for every real $b\ge0$.
Our proof uses an identity of Andrews~\cite[Section~3]{Andrews}  that expresses the product
\[\prod_{k=1}^{n}(1+2xq^k+q^{2k})\] 
as a sum of shifted Gaussian polynomials  whose weights are the Chebyshev polynomials $V_j(x)$ of the third kind. To apply this expansion to $B_n(q;\beta)$, we set $x=1+\beta/2$
and show that the resulting weights $V_j(1+\beta/2)$ belong to
$\Zpos[\beta]$ for $0\le j\le n$.
Since the shifted Gaussian polynomials have unimodal coefficient sequences symmetric about $N$, the desired coefficientwise unimodality follows.

Our second result concerns a refinement of the size generating function for partitions in a rectangle. For integers \(k \ge 2\) and \(L \ge 1\), let
\[
\mathcal{P}_{k,L}
=
\left\{
  \lambda = (\lambda_1,\ldots,\lambda_k) \in \mathbb{Z}^k
  \;\middle|\;
  L \ge \lambda_1 \ge \cdots \ge \lambda_k \ge 0
\right\}
\]
denote the set of partitions whose Young diagrams fit inside a
\(k \times L\) rectangle, with zeros appended as necessary to represent
each partition as a \(k\)-tuple. For \(\lambda \in \mathcal{P}_{k,L}\),
let \(|\lambda| = \sum_{i=1}^{k} \lambda_i\) denote its size.
The classical generating function for these partitions~\cite[Theorem~3.1]{Andrews1976} is
\[
\sum_{\lambda \in \mathcal{P}_{k,L}} q^{|\lambda|}
=
\begin{bmatrix} L+k \\ k \end{bmatrix}_{q},
\]
where $\gbinom{m}{\ell}$ denotes the
Gaussian binomial coefficient. Cayley~\cite{Cayley} conjectured the unimodality of these polynomials, and Sylvester~\cite{Sylvester} proved it. O'Hara~\cite{OHara} later gave a constructive proof.

Pak and Panova
\cite[Theorem~1.1]{PakPanova} proved a related
unimodality result for partitions in a rectangle with a fixed number
of distinct positive part sizes marked. Here we mark successive removals
of the staircase \(\delta_k=(k-1,k-2,\ldots,1,0)\). For $\lambda\in\mathcal P_{k,L}$, define
\[
 g(\lambda)=\min_{1\le i<k}(\lambda_i-\lambda_{i+1}).
\]
Then $g(\lambda)$ is the largest integer $d \ge 0$ for which $\lambda-d\delta_k$ is a partition. We label the successive removals by
\(1,\ldots,g(\lambda)\) and may mark any subset of them.
Assigning a weight \(\beta\) to each marked removal gives
\begin{equation}\label{eq:F}
 F_{k,L}(q;\beta)
 =\sum_{\lambda\in\mathcal P_{k,L}}(1+\beta)^{g(\lambda)}q^{|\lambda|}
 =\sum_{m=0}^{kL}f_{k,L,m}(\beta)q^m.
\end{equation}
At \(\beta=0\), the polynomial reduces to
\[F_{k,L}(q;0)=\genfrac{[}{]}{0pt}{}{L+k}{k}_q.\]

We group nonempty markings by their last marked step.
Then \(F_{k,L}(q;\beta)\) is a sum of shifted Gaussian polynomials
with weights in \(\Zpos[\beta]\). These polynomials are unimodal and symmetric
about the same center \(kL/2\), so their weighted sum is symmetric and
coefficientwise unimodal in \(q\).

This paper is organized as follows. In Section~\ref{sec:expansion}, we specialize Andrews's identity
to express \(B_n(q;\beta)\) as a weighted sum of shifted Gaussian
polynomials and use their unimodality to prove its coefficientwise
unimodality in \(q\). In Section~\ref{sec:rectangle}, we derive an explicit
formula for the partition polynomial \(F_{k,L}(q;\beta)\) and then
prove its coefficientwise unimodality in \(q\).

\section{Coefficientwise unimodality of \(B_n(q;\beta)\)}\label{sec:expansion}

We apply Andrews's identity to the polynomial \(B_n(q;\beta)\)
defined in~\eqref{eq:B}. Throughout this section, for an integer $n\ge 1$, let
\(N=\binom{n+1}{2}\) and \(s_j=\binom{j+1}{2}\) for \(j\geq 0\).
For integers $0\le \ell\le m$, we write
\[
 \gbinom{m}{\ell}=\prod_{i=1}^{\ell}\frac{1-q^{m-\ell+i}}{1-q^i},
 \qquad \gbinom{m}{0}=1.
\]

\begin{lemma}\label{lem:expansion}
For every integer \(n\geq 1\),
\begin{equation}\label{eq:expansion}
 B_n(q;\beta)=\sum_{j=0}^{n} C_j(\beta)\,q^{s_j}\gbinom{2n+1}{n-j},
\end{equation}
where
\begin{equation*}
 C_j(\beta)=\sum_{r=0}^{j}\binom{j+r}{2r}\beta^r.
\end{equation*}
\end{lemma}

\begin{proof}
Let \(V_j(x)\) denote the \(j\)th Chebyshev polynomial of the third kind, characterized by
\begin{equation}
\label{eq:Vj}
V_j(x)=
\begin{cases}
1, & j=0,\\
2x-1, & j=1,\\
2xV_{j-1}(x)-V_{j-2}(x), & j>1.
\end{cases}
\end{equation}
Specializing Andrews's identity~\cite[Eq.~(3.5)]{Andrews} at
\(x=1+\beta/2\) gives
\begin{align*}
B_n(q;\beta)
&= \prod_{k=1}^{n}\bigl(1+(2+\beta)q^k+q^{2k}\bigr) \\
&= \sum_{j=0}^{n} V_j(1+\beta/2)\,q^{s_j}\gbinom{2n+1}{n-j}.
\end{align*}
It remains to show that \(V_j(1+\beta/2)=C_j(\beta)\). This formula also follows from the expansion of \(V_j(x)\) in powers of \(x-1\) recorded by Kim et al.~\cite[Eq.~(2.6)]{KimEtAl}. For a direct derivation, set
\[
\mathcal{V}(u)=\sum_{j\ge 0} V_j(1+\beta/2)u^j.
\]
By the recurrence and the initial values~\eqref{eq:Vj}, we obtain
\[(1-(\beta+2)u+u^2)\mathcal{V}(u) = 1-u.\]
Then expanding \(\mathcal{V}(u)\) as a formal power series in \(u\), we get
\begin{align*}
\mathcal{V}(u)
&= \frac{1-u}{1-(\beta+2)u+u^2} \\
&= \frac{1}{1-u}\left(1-\frac{\beta u}{(1-u)^2}\right)^{-1} \\
&= \sum_{r\ge 0}\frac{\beta^r u^r}{(1-u)^{2r+1}}.
\end{align*}
Taking the coefficient of $u^j$ and using the binomial series yields
\begin{align*}
V_j(1+\beta/2)
&= \bigl[u^{j}\bigr]\mathcal{V}(u)\\
&= \sum_{r=0}^{j} \beta^r \bigl[u^{j-r}\bigr](1-u)^{-(2r+1)} \\
&= \sum_{r=0}^{j} \binom{j+r}{2r}\beta^r = C_j(\beta).
\end{align*}
Substituting this expression into the expansion of \(B_n(q;\beta)\)
proves~\eqref{eq:expansion}.
\end{proof}

The weights \(C_j(\beta)\) in~\eqref{eq:expansion} have nonnegative integer 
coefficients. To analyze the shifted Gaussian polynomials in this
expansion, we recall the symmetry and unimodality of Gaussian binomial
coefficients~\cite{OHara,Sylvester}. For integers $0\le \ell\le m$, if $\gbinom{m}{\ell}=\sum_{h=0}^{D}g_h q^h$, where $D=\ell(m-\ell)$, then we have
\begin{equation}\label{eq:gaussian-symmetry}
 g_h=g_{D-h}\qquad(0\leq h\leq D)
\end{equation}
and
\begin{equation}\label{eq:gaussian-unimodality}
 0\leq g_0\leq g_1\leq\cdots\leq g_{\lfloor D/2\rfloor}.
\end{equation}

\begin{theorem}\label{thm:main}
For every integer \(n\geq 1\), the polynomial \(B_n(q;\beta)\) is symmetric
about $N$ and coefficientwise unimodal in \(q\).
In particular, \(B_n(q;b)\) is unimodal in \(q\) for every real \(b\geq 0\).
\end{theorem}

\begin{proof}
For \(0\leq j\leq n\), write
\[
 P_j(q)=q^{s_j}\gbinom{2n+1}{n-j}=\sum_{m=0}^{2N}p_{j,m}q^{m}.
\]
Then~\eqref{eq:expansion} becomes
\(B_n(q;\beta)=\sum_{j=0}^{n}C_j(\beta)P_j(q)\). To determine the coefficient $p_{j,m}$, let
\[
 G_j(q)=\gbinom{2n+1}{n-j}=\sum_{h=0}^{D_j}g_{j,h}q^h,
\]
where
\[\qquad D_j=(n-j)((2n+1)-(n-j))=2N-2s_j.\]
Since 
\[P_j(q)=q^{s_j}G_j(q),\] 
its lowest and highest degrees are
\(s_j\) and \(s_j+D_j=2N-s_j\). Extend \(g_{j,h}\) by zero outside \(0\le h\le D_j\). Then we get
\[p_{j,m} = g_{j,m-s_j}\qquad (0\leq m\leq 2N).\]
By~\eqref{eq:gaussian-symmetry} and the zero extension, we have
\[
 p_{j,2N-m}=g_{j,D_j-(m-s_j)}=g_{j,m-s_j}=p_{j,m}
 \qquad (0\leq m\leq 2N).
\]
Thus the coefficients of \(P_j(q)\) are symmetric about \(N\).

With the zero extension above, the inequality \eqref{eq:gaussian-unimodality} gives
\(g_{j,h-1}\le g_{j,h}\) for every integer \(h\le D_j/2\).
For \(1\le m\le N\), we have \(m-s_j\le N-s_j=D_j/2\). Hence
\[
 d_{j,m}:=p_{j,m}-p_{j,m-1}
 =g_{j,m-s_j}-g_{j,m-s_j-1}\ge0.
\]
The coefficients are therefore nondecreasing up to degree \(N\). Together with the symmetry, this shows that $P_j(q)$ is unimodal.

By extracting the coefficient of \(q^m\) from~\eqref{eq:expansion}, we obtain
\[
b_{n,m}(\beta)
=\sum_{j=0}^{n}C_j(\beta)\,[q^m]P_j(q)
=\sum_{j=0}^{n}C_j(\beta)p_{j,m}
\qquad (0\le m\le 2N).
\]
Since \(p_{j,2N-m}=p_{j,m}\) for every \(j\), it follows that \(b_{n,2N-m}(\beta)=b_{n,m}(\beta)\). Thus the polynomial $B_n(q; \beta)$ is symmetric about $N$. 

For \(1\leq m\leq N\), substituting the formula for \(C_j(\beta)\)
from Lemma~\ref{lem:expansion} and collecting powers of \(\beta\) gives
\begin{equation*}\label{eq:diff}
 \begin{aligned}
 b_{n,m}(\beta)-b_{n,m-1}(\beta)
 &=\sum_{j=0}^{n} C_j(\beta)d_{j,m}\\
 &=\sum_{r=0}^{n}
     \left(\sum_{j=r}^{n}\binom{j+r}{2r}d_{j,m}\right)\beta^r.
 \end{aligned}
\end{equation*}
Each inner sum is a nonnegative integer. Thus
\(b_{n,m}(\beta)-b_{n,m-1}(\beta)\in\Zpos[\beta]\), which proves
coefficientwise unimodality. Evaluating at any real \(b\geq0\) gives
the unimodality of $B_n(q; b)$.
\end{proof}

For a fixed power of \(\beta\), the expansion also determines exactly
which powers of \(q\) occur. Let \(H_{n,r}(q)=[\beta^r]B_n(q;\beta)\). We use the notation from the proof of
Theorem~\ref{thm:main}.

\begin{corollary}\label{cor:fixed}
For integers $n\ge 1$ and \(0\leq r\leq n\), the coefficient of \(q^m\) in \(H_{n,r}(q)\)
is positive precisely when \(s_r\leq m\leq 2N-s_r\). On this
interval the coefficients are symmetric about \(N\) and unimodal.
\end{corollary}

\begin{proof}
By taking the coefficient of \(\beta^r\) on both sides of~\eqref{eq:expansion}, we obtain
\begin{align*}
 H_{n,r}(q)&=\sum_{j=r}^{n}\binom{j+r}{2r}P_j(q).
 \end{align*}
In particular, $H_{n,r}(q)$ is a polynomial in $q$ of degree at most $2N$. Comparing coefficients of $q^m$ in this identity, we find
 \begin{align*}
 h_m:=[q^m]H_{n,r}(q)&=\sum_{j=r}^{n}\binom{j+r}{2r}p_{j,m}\qquad (0\le m\le 2N).
\end{align*}
The proof of Theorem~\ref{thm:main} shows that the coefficients of each \(P_j(q)\) are symmetric about \(N\) and are nondecreasing up to degree \(N\). It follows that
\begin{align}\label{hsym}
 h_{2N-m}
 &=\sum_{j=r}^{n}\binom{j+r}{2r}p_{j,2N-m}=h_m
 &&(0\le m\le 2N)
 \end{align}
 and
 \begin{align}\label{huni}
 h_m-h_{m-1}
 &=\sum_{j=r}^{n}\binom{j+r}{2r}d_{j,m}\ge0
 &&(1\le m\le N).
\end{align}
Thus, we conclude that the coefficient sequence of the polynomial $H_{n,r}(q)$ is symmetric about \(N\) and unimodal.

Since \(P_j(q)=q^{s_j}G_j(q)\) and \(G_j(0)=1\), we have
\[
 p_{j,m}=0\quad(m<s_j),\qquad p_{j,s_j}=1.
\]
The sequence \(s_j=j(j+1)/2\)
is strictly increasing, so \(m<s_r\) implies \(m< s_j\) for all $j\ge r$. 
Hence
\begin{align}\label{hm}
 h_m=\sum_{j=r}^{n}\binom{j+r}{2r}{p_{j,m}}=0
 \qquad(0\le m<s_r).
\end{align}
At \(m=s_r\), only the term with $j = r$ contributes, so
\[
 h_{s_r}
 =\binom{2r}{2r}{p_{r,s_r}}
  +\sum_{j=r+1}^{n}\binom{j+r}{2r}{p_{j,s_r}}
 =1.
\]
 Using the symmetry in~\eqref{hsym} and the monotonicity in~\eqref{huni}, we find
\begin{equation}\label{hranges}
\begin{aligned}
 h_m&\ge h_{s_r}=1     &&(s_r\le m\le N),\\
 h_m&=h_{2N-m}\ge1     &&(N<m\le 2N-s_r),\\
 h_m&=h_{2N-m}=0       &&(2N-s_r<m\le 2N).
\end{aligned}
\end{equation}
Combining~\eqref{hm} and~\eqref{hranges}, we conclude that
\(h_m>0\) if and only if \(s_r\le m\le 2N-s_r\).
\end{proof}

\begin{remark}
The nonzero coefficients of \(H_{n,r}(q)\) in Corollary~\ref{cor:fixed}
need not increase strictly up to the middle.
Indeed, setting \(r=n-1\) in the expansion for \(H_{n,r}(q)\), we obtain
\[
 H_{n,n-1}(q)=q^{N-n}(1+q+\cdots+q^{2n})+(2n-1)q^N.
\]
Its coefficients in degrees \(N-n,\ldots,N+n\) are
\[
 \underbrace{1,\ldots,1}_{n\text{ entries}},\quad
 2n,\quad
 \underbrace{1,\ldots,1}_{n\text{ entries}}.
\]
For \(n\ge2\), the first two of these coefficients are both \(1\).
\end{remark}
\section{Coefficientwise unimodality of staircase-marked partition polynomials}\label{sec:rectangle}
We now apply the Gaussian binomial expansion method to the staircase-marked
polynomial $F_{k,L}(q;\beta)$ defined in~\eqref{eq:F}.
\begin{theorem}\label{t3.1}
For integers $k\ge 2$ and $L\ge 1$, the polynomial $F_{k,L}(q;\beta)$ is
symmetric about $kL/2$ and coefficientwise unimodal in $q$. In particular,
$F_{k,L}(q;b)$ is unimodal in $q$ for every real $b\ge 0$.
\end{theorem}

\begin{proof}
Put
\[
  R=\left\lfloor\frac{L}{k-1}\right\rfloor,\qquad
  D=kL.
\]
Since 
\[(k-1)g(\lambda)\le \sum_{i=1}^{k-1}(\lambda_{i}-\lambda_{i+1})=\lambda_1-\lambda_k\le L,\] 
we have
\[0\le g(\lambda)\le R.\]
 For $0\le d\le R$, let
\[
  A_d(q)=\sum_{\substack{\lambda\in\mathcal{P}_{k,L}\\g(\lambda)\ge d}}
  q^{|\lambda|}.
\]
The map $\lambda\mapsto\lambda-d\delta_k$ is a bijection from
$\{\lambda\in\mathcal{P}_{k,L}:g(\lambda)\ge d\}$ onto
$\mathcal{P}_{k,L-(k-1)d}$, with inverse $\mu\mapsto\mu+d\delta_k$.
Indeed, if $g(\lambda)\ge d$, then $\mu=\lambda-d\delta_k$ satisfies
$\mu_i-\mu_{i+1}=\lambda_i-\lambda_{i+1}-d\ge 0$ for $1\le i<k$,
$\mu_k=\lambda_k\ge 0$, and $\mu_1\le L-(k-1)d$.
Conversely, for any $\mu\in\mathcal{P}_{k,L-(k-1)d}$, the partition $\lambda = \mu + d\delta_k$ belongs to $\mathcal{P}_{k,L}$ and satisfies $g(\lambda) \ge d$.
Here $\mathcal{P}_{k,0}=\{(0,\ldots,0)\}$ when $L=(k-1)d$.
Since $|\lambda|=|\mu|+d|\delta_k|$, the size generating polynomial for the
smaller rectangle gives
\begin{equation}\label{eq:staircase-gap}
  \begin{aligned}
    A_d(q)&=\sum_{\mu\in\mathcal{P}_{k,L-(k-1)d}} q^{|\mu|+d|\delta_k|}\\
          &=q^{d|\delta_k|}\genfrac{[}{]}{0pt}{}{L+k-(k-1)d}{k}_q.
  \end{aligned}
\end{equation}
Equation~\eqref{eq:staircase-gap} is also a special case of Uncu's
bounded-gap formula \cite[Eq.~(2.23)]{Uncu}.

The empty marking contributes $A_0(q)$. For a partition \(\lambda\) with \(g(\lambda)\ge d\), a marking whose last marked step is \(d\) consists of step \(d\) and an arbitrary subset of the first \(d-1\) steps. The total weight of these markings is \(\beta(1+\beta)^{d-1}\). Hence
\begin{equation}\label{eq:staircase-expansion}
  F_{k,L}(q;\beta)
  =A_0(q)+\sum_{d=1}^{R}\beta(1+\beta)^{d-1}A_d(q).
\end{equation}
Let \(a_{d,m}=[q^m]A_d(q)\). Taking the coefficient of \(q^m\)
in~\eqref{eq:staircase-expansion} and using~\eqref{eq:F} gives
\begin{equation}\label{eq:rectangle-coefficients}
 f_{k,L,m}(\beta)
 =a_{0,m}+\sum_{d=1}^{R}\beta(1+\beta)^{d-1}a_{d,m}
 \qquad (0\le m\le D).
\end{equation}

Note that $|\delta_{k}| = k(k-1)/2$. By~\eqref{eq:staircase-gap}, the Gaussian polynomial in $A_d(q)$ has degree $D_d:=k\bigl(L-(k-1)d\bigr)=D-2d|\delta_k|$, so each shifted Gaussian polynomial $A_d(q)$ has lowest degree $d|\delta_k|$, highest degree $D-d|\delta_k|$, and center of symmetry
\[
 d|\delta_k|+\frac{k(L-(k-1)d)}{2}=\frac{D}{2}.
\]
Hence, combining~\eqref{eq:gaussian-symmetry} and~\eqref{eq:gaussian-unimodality}, we obtain
 \begin{align}\label{bsym}
 a_{d,m}&=a_{d,D-m} \qquad(0\le m\le D)
  \end{align}
  and
   \begin{align}\label{buni}
 a_{d,m}-a_{d,m-1}&\ge0 \qquad(1\le m\le\lfloor D/2\rfloor).
 \end{align}
Using~\eqref{eq:rectangle-coefficients} and~\eqref{bsym}, we get
\[
 f_{k,L,m}(\beta)=f_{k,L,D-m}(\beta)\qquad (0\le m\le D).
\]
For \(1\le m\le\lfloor D/2\rfloor\), subtracting the \(m-1\) case
of~\eqref{eq:rectangle-coefficients} from the \(m\) case yields
\[
 \begin{aligned}
 f_{k,L,m}(\beta)-f_{k,L,m-1}(\beta)
 &=a_{0,m}-a_{0,m-1}\\
 &\quad+\sum_{d=1}^{R}\beta(1+\beta)^{d-1}
       (a_{d,m}-a_{d,m-1})\in\Zpos[\beta].
 \end{aligned}
\]
The inclusion follows from~\eqref{buni} and the
nonnegative of the weight coefficients. Evaluating at any real \(b\ge0\)
 gives the unimodality of $F_{k,L}(q; b)$.
\end{proof}

For a fixed power of $\beta$, the expansion also determines exactly
which powers of $q$ occur. For each integer
\(r\ge0\), let 
\[G_{k,L,r}(q)=[\beta^r]F_{k,L}(q;\beta)=\sum_{\lambda\in\mathcal P_{k,L}}\binom{g(\lambda)}{r}q^{|\lambda|}.\]
We retain the notation introduced in the proof of
Theorem~\ref{t3.1}.
\begin{corollary}
For integers $k \ge 2$, $L \ge 1$, and $0\le r\le R$, the coefficient of $q^m$ in $G_{k,L,r}(q)$ is
positive precisely when $r|\delta_k|\le m\le D-r|\delta_k|$. On this interval the
coefficients are symmetric about $D/2$ and unimodal.
\end{corollary}

\begin{proof}
By taking the coefficient of \(\beta^r\) in~\eqref{eq:staircase-expansion},
we obtain
\begin{equation}\label{eq:rectangle-fixed}
 G_{k,L,r}(q)=
 \begin{cases}
  A_0(q), & r=0,\\[2pt]
  \displaystyle\sum_{d=r}^R\binom{d-1}{r-1}A_d(q),
      & 1\le r\le R,\\[4pt]
  0, & r>R.
 \end{cases}
\end{equation}
For \(0\le r\le R\), let \(t=r|\delta_k|\) and
\(g_m=[q^m]G_{k,L,r}(q)\). In~\eqref{eq:rectangle-fixed}, \(A_r(q)\)
has weight \(1\). By~\eqref{eq:staircase-gap}, the lowest-degree term of \(A_r(q)\) is 
\(q^t\), and any summand with $d > r$ has lowest degree \(d|\delta_k|>t\).
Thus
\begin{equation}\label{eq:rectangle-lower-end}
 G_{k,L,r}(q)=q^t+\sum_{m=t+1}^{D}g_m q^m.
\end{equation}
In particular, \(g_t=1\) and \(g_m=0\) for \(0\le m<t\).

Let \(M=\lfloor D/2\rfloor\). Taking the coefficient of \(\beta^r\)
in the relations from the proof of Theorem~\ref{t3.1}, we find
\begin{align*}
 g_{D-m}&=g_m &&(0\le m\le D),\\
 g_m-g_{m-1}
 &=[\beta^r]\bigl(f_{k,L,m}(\beta)-f_{k,L,m-1}(\beta)\bigr)\ge0
 &&(1\le m\le M).
\end{align*}
These relations establish symmetry about \(D/2\) and unimodality.
Since \(2t=rk(k-1)\le D\), we have \(t\le M\). Using monotonicity
and symmetry, we obtain
\begin{align}
 g_m&\ge g_t=1     &&(t\le m\le M),\notag\\
 g_m&=g_{D-m}\ge1 &&(M<m\le D-t),\label{eq:rectangle-support-ranges}\\
 g_m&=g_{D-m}=0   &&(D-t<m\le D).\notag
\end{align}
Combining~\eqref{eq:rectangle-lower-end} and~\eqref{eq:rectangle-support-ranges},
we conclude that \(g_m>0\)  if and only if \(t\le m\le D-t\).
\end{proof}

\end{document}